\documentclass[11pt]{article}
\usepackage[T1]{fontenc}
\usepackage[utf8]{inputenc}
\usepackage{amsmath,amssymb,amsthm,microtype}
\usepackage[colorlinks=true,linkcolor=blue,citecolor=blue,urlcolor=blue]{hyperref}
\newtheorem{theorem}{Theorem}[section]
\newtheorem{lemma}[theorem]{Lemma}
\newtheorem{proposition}[theorem]{Proposition}
\newtheorem{corollary}[theorem]{Corollary}
\theoremstyle{definition}
\newtheorem{definition}[theorem]{Definition}
\newtheorem{remark}[theorem]{Remark}
\newcommand{\R}{\mathbb R}
\newcommand{\Z}{\mathbb Z}
\newcommand{\T}{\mathbb T}
\newcommand{\nrm}[1]{\lVert #1\rVert}
\title{Diagonal Approximation in Prime-Square Chains:\\ A Joint Summary of Results and Computations}
\author{Irina Yaroshevskaya}
\date{}
\begin{document}
\maketitle

\begin{abstract}
For a prime $p$ let $P_p(k)=\sup_{n\ge1}\nrm{k/p^{n^2}}$, where $\nrm{t}$ is the distance from $t$ to the nearest integer. We summarize the author's articles \cite{PSM,TP,Cert,TPP,TPC} on simultaneous (``diagonal'') approximation of integer targets in the metrics $P_p$, and add short proofs. \emph{Proved.} For a set $S$ of $s$ primes and $0<\delta\le1/2$ the ball $\{k:\max_{p\in S}P_p(k)<\delta\}$ contains a positive integer at most $2^{4s^2h^2}$, $h=\lceil\log_2\lceil2/\delta\rceil\rceil$, and the logarithm of the least such integer is of order $\log^2(1/\delta)$ with explicit constants; for one prime the number of ball elements up to $e^{BL^2}$ ($L=\log(1/\delta)$, $B>1/(4\log p)$) is $\exp\bigl((\sqrt B-1/(2\sqrt{\log p}))^2L^2+O(L)\bigr)$. Diagonal density holds for every pair of primes; under diagonal density the gcd of the ball is determined and the residues modulo different primes are independent. \emph{Conditional.} For a finite set of primes, density follows from a finiteness hypothesis on \emph{close triples} of periods $p^{n^2}$. For primes $p<q<r$ this hypothesis is equivalent to $n\max(\nrm{n\alpha},\nrm{n\beta})/\log^2n\to\infty$, where $\alpha=\sqrt{\log p/\log q}$ and $\beta=\sqrt{\log p/\log r}$; it holds for Lebesgue-almost every real pair $(\alpha,\beta)$ (a statement about real parameters, not about triples of primes), follows from an irrationality-exponent hypothesis $(\mathrm H_J)$ with $J<3$, and implies that quartic forms in $\log p,\log q,\log r$ do not vanish, which is not known for any triple of primes. Hence, by this route, density for $2,3,5$ is conditional. \emph{Computer-assisted.} For $2,3,5$ a lattice enumeration with interval-certified input gives $|h\cdot v|\ge1.1\cdot10^{-4}\nrm{h}^{-2}$ for all integer $h$ of norm at most $2^{3000}$ (a finite-range statement), excludes close triples of the explicit window (diameter at most $(1+\lfloor\log_2n\rfloor)^2\log2$, no other period inside) for $10^{17}\le n\le5\cdot10^{1805}$, so that exactly $38$ close triples of this window exist for $n\le5\cdot10^{1805}$ (listed explicitly; a statement about this finite range, not a finiteness theorem); the Fourier loss at each is numerically estimated at most $3\cdot10^{-47}$ (double precision, not outward-rounded), and with annulling windows the cumulative loss is $O(\log\log X)$, given the cited lemmas; exact counts certify finite ranges of shifted targets, including the least integer with joint error below $1/57$ at $2,3,5$. Elementary steps are checked in Lean~4. Unconditional density for $2,3,5$ and a uniform height bound for shifted targets are not obtained here. \emph{Coming soon.} A forthcoming article proves diagonal density for any three pairwise coprime bases, and so for $2,3,5$.
\end{abstract}

\section{Setting and sources}\label{sec:setting}
Let $\nrm{t}=\min_{z\in\Z}|t-z|$. For a prime $p$ and $k\in\Z$ put
\[
P_p(k)=\sup_{n\ge1}\nrm{\frac{k}{p^{n^2}}},\qquad P_S(k)=\max_{p\in S}P_p(k)\quad(S\text{ a finite set of primes}).
\]
Each $P_p$ is a translation-invariant metric on $\Z$ (the \emph{$p$-square metric}); let $X_p$ be the completion of $(\Z,P_p)$. The one-prime topology is the divisibility-chain topology of Au{\ss}enhofer and de la Barrera Mayoral, with continuous character parameters $\Z[1/p]/\Z$ \cite[Theorem~4.4]{ABM}.

\begin{definition}
\emph{Diagonal density} $\mathrm{DD}(S)$ is the statement: for every $\delta>0$ and all integers $(a_p)_{p\in S}$ there is $k\in\Z$ with $P_p(k-a_p)<\delta$ for every $p\in S$. Equivalently, the diagonal image of $\Z$ is dense in $\prod_{p\in S}X_p$.
\end{definition}
\noindent The sources are: \cite{PSM} (structure, density criterion, modified chains), \cite{TP} (exploratory criteria, ordered CRT searches, conditional reductions), \cite{Cert} (an exact certificate for a shifted target), \cite{TPP} (Fourier loss at close triples and annulling windows), \cite{TPC} (the continuation of \cite{TPP}: pigeonhole transference, exhaustive range, plane census, the final step of the density argument), and \cite{MP} (the mixed-prime character group). Statements below are quoted from these articles; ``proof'' means a short derivation that cites them. Statements marked \emph{computer-assisted} rest on finite computations (exact integer or rational arithmetic, interval arithmetic, or decimal arithmetic with margins far above the rounding error, as stated in each case) whose programs are in the research archive of \cite{TPP,TPC}; they are not independently reproduced by another author.

\medskip\noindent\textbf{Division of the material between \cite{TPP} and \cite{TPC}.} The article \cite{TPP} contains the census to $n\le10^{40}$, the loss bounds, the annulling windows and a finiteness theorem under $(\mathrm H_J)$ proved by a convex-body transference. The continuation \cite{TPC} contains the following, which are stated and sketched in Sections~\ref{sec:triples}--\ref{sec:lean} of the present article: (a)~the pigeonhole form of the transference (Lemma~\ref{lem:pigeon}), which gives the explicit constants $M=\lceil\sqrt{3n}\rceil$ and $n|h\cdot v|\le2M\delta$ and is checked in Lean; (b)~the exhaustive search for all $h\in\Z^3\setminus\{0\}$ with $\nrm{h}_\infty\le2^{3000}$ satisfying the screening threshold $|h\cdot v|\nrm{h}_\infty^2\le1/4$ (every other vector in that range has a larger product; this is not an enumeration of the whole cube) and the resulting exclusion of close triples for $10^{17}\le n\le5\cdot10^{1805}$ (Theorem~\ref{thm:exh}); (c)~the independent census by plane normals for $n<2^{61}$ and the lists of $A$-close triples for $A\le100$; (d)~independent cross-checks of the enumeration in a second language (C\#, all $(h_1,h_2)$ with $\nrm{h}_\infty\le65536$) and the Lean module \texttt{TPPTransfer}; (e)~the results for any three primes (the subsection ``Any three primes'' below) and the Lean module \texttt{TPPGeneral}. The Lean modules are in the repository cited in Section~\ref{sec:lean}; the other programs and outputs are in the research archive folder \texttt{ThreePrimePlus\_certificates} described in \cite{TPC}.

\section{Results on the prime-square metrics \cite{PSM}}\label{sec:psm}
For a prime $p$ and $\delta>0$ put $a_p(\delta)=\min\{a\in\Z_{\ge0}:p^{-(2a+1)}<\delta\}$ and $D_S(\delta)=\prod_{p\in S}p^{a_p(\delta)^2}$. Let $g_S(\delta)$ be the positive gcd of $\{k\in\Z:P_S(k)<\delta\}$.

\begin{theorem}[Universal divisor and gcd]\label{thm:gcd}
For every finite $S$ and $\delta>0$ every $k$ with $P_S(k)<\delta$ is divisible by $D_S(\delta)$. If $\mathrm{DD}(S)$ holds then $g_S(\delta)=D_S(\delta)$, and a vector $(m_p)_{p\in S}$ of nonnegative integers is the valuation vector $(v_p(k))_{p\in S}$ of some nonzero $k$ with $P_S(k)<\delta$ if and only if $p^{m_p-j^2}<\delta$ for each $p$, where $j=\lfloor\sqrt{m_p}\rfloor+1$.
\end{theorem}
\begin{proof}
If $v_p(k)=m$, the coordinate with denominator $p^{j^2}$ has distance at least $p^{m-j^2}$ from an integer \cite[Lemma on valuation shells]{PSM}; this gives necessity and the universal divisor. Sufficiency uses $\mathrm{DD}(S)$ with targets $p^{m_p}$ \cite[Theorem on valuation vectors]{PSM}.
\end{proof}

Let $u_S(\delta)$ denote the least positive integer $k$ with $P_S(k)<\delta$. The next two results are unconditional: they use no joint approximation, only the pigeonhole principle and the universal divisor of Theorem~\ref{thm:gcd}.

\begin{theorem}[Explicit upper bound]\label{thm:upper}
Let $|S|=s$, $0<\delta\le1/2$, $m=\lceil2/\delta\rceil$, $h=\lceil\log_2m\rceil$ and $N=2^{4s^2h^2}$. There is an integer $k$ with $1\le k\le N$ and $P_S(k)<\delta$. Hence $D_S(\delta)\le u_S(\delta)\le2^{4s^2h^2}$.
\end{theorem}
\begin{proof}
Put $T=4s^2h^2+h$ and $r=\lfloor\sqrt T\rfloor$, and retain the $d=sr$ coordinates $(p,n)$, $p\in S$, $1\le n\le r$. Then $r\le4sh$, so $m^d\le2^{hd}\le N$. Send each $x\in\{0,\dots,N\}$ to the vector of the indices of the $m$ equal half-open intervals containing the fractional parts of $x/p^{n^2}$ at the retained coordinates. Two integers $x<y$ share a vector, and $k=y-x\le N$ has $\nrm{k/p^{n^2}}<1/m\le\delta/2$ at every retained coordinate. At an omitted coordinate $p^{n^2}\ge2^{n^2}>2^T\ge2N/\delta$, so $\nrm{k/p^{n^2}}\le N/p^{n^2}<\delta/2$. The lower bound is Theorem~\ref{thm:gcd} \cite[Theorem on an explicit upper bound]{PSM}.
\end{proof}

\begin{theorem}[Logarithmic order]\label{thm:order}
For a finite set $S$ of primes put
\[
c_S=\frac14\sum_{p\in S}\frac1{\log p},\quad A_S=\sum_{p\in S}\frac1{\sqrt{\log p}},\quad x_S=\Bigl(\frac{A_S+\sqrt{A_S^2-4c_S}}2\Bigr)^2 ,
\]
so that $A_S^2-4c_S=2\sum_{\{p,q\}\subseteq S}(\log p\log q)^{-1/2}\ge0$ and $c_S\le x_S<A_S^2$. With $L=\log(1/\delta)$,
\[
c_S\le\liminf_{\delta\downarrow0}\frac{\log u_S(\delta)}{L^2}\le\limsup_{\delta\downarrow0}\frac{\log u_S(\delta)}{L^2}\le x_S ,
\]
and for one prime $x_S=c_S=1/(4\log p)$, so the limit exists.
\end{theorem}
\begin{proof}[Outline; full proof in \cite{PSM}]
Since $a_p(\delta)=L/(2\log p)+O(1)$, $\log D_S(\delta)=c_SL^2+O_S(L+1)$, which with Theorem~\ref{thm:gcd} gives the lower bound. For the upper bound fix $B>x_S$, put $D=D_S(\delta)$, $N_0=e^{BL^2}$ and apply the pigeonhole argument above to the multiples $Dj$, $0\le j\le N_0/D$: the coordinates with $n\le a_p(\delta)$ vanish identically, and only $d'\le(A_S\sqrt B-2c_S)L+O(1)$ coordinates remain. The pigeonhole condition $m^{d'}<M+1$ reads $(A_S\sqrt B-2c_S)L^2<(B-c_S)L^2$ to leading order, i.e.\ $B-A_S\sqrt B+c_S>0$, which holds exactly when $\sqrt B>(A_S+\sqrt{A_S^2-4c_S})/2$.
\end{proof}
For $S=\{2,3\}$ numerically $c_S\approx0.588$ and $x_S\approx3.366$. A heuristic random model predicts $\log u_S\sim x_S L^2$; this is not proved, and the gap between $c_S$ and $x_S$ for $|S|\ge2$ is open.

\begin{proposition}[One-prime count \cite{PSM}]\label{prop:count}
Let $p$ be a prime, $L=\log(1/\delta)$, $c_p=1/(4\log p)$, let $B>c_p$ be fixed and $X=\lfloor\exp(BL^2)\rfloor$. The number $N_p$ of integers $k\in[0,X]$ (including $k=0$) with $P_p(k)<\delta$ (strict inequality) satisfies, as $\delta\downarrow0$ (the implied constant depends on $p$ and $B$),
\begin{align*}
\log N_p&=\Bigl(B-\sqrt{B/\log p}+c_p\Bigr)L^2+O(L)\\
&=\bigl(\sqrt B-\sqrt{c_p}\bigr)^2L^2+O(L)\qquad(\delta\downarrow0).
\end{align*}
\end{proposition}
\begin{proof}
Put $q_j=p^{j^2}$ and $R_j=q_{j+1}/q_j=p^{2j+1}$. Let $a=a_p(\delta)$ be the forced index, so that $p^{-(2a+1)}<\delta\le p^{-(2a-1)}$ for $a\ge1$; thus $2a-1\le L/\log p<2a+1$ and $a=L/(2\log p)+O(1)$. By the universal divisor of Theorem~\ref{thm:gcd}, every $k$ with $P_p(k)<\delta$ is a multiple of $q_a$, and every multiple of $q_a$ has norm $0$ at the coordinates $j\le a$. Let $s$ be the last index with $q_s\le X$; then $s^2\log p\le\log X<(s+1)^2\log p$ and $s=L\sqrt{B/\log p}+O(1)$. Since $B>c_p$ we have $\sqrt{B/\log p}>1/(2\log p)$, hence $s-a=L\bigl(\sqrt{B/\log p}-1/(2\log p)\bigr)+O(1)\to\infty$, and $s\ge a+1$ for small $\delta$.

\emph{Admissible residues.} For $j\ge a$ call $u\bmod q_j$ \emph{admissible} if $q_a\mid u$ and $\lVert u/q_i\rVert<\delta$ for $a<i\le j$ (this depends only on $u\bmod q_j$ because $q_i\mid q_j$); let $n_j$ be their number, so $n_a=1$. The lifts of an admissible $u$ to residues modulo $q_{j+1}$ are $u+mq_j$, $0\le m<R_j$, and such a lift is admissible exactly when $\lVert(u+mq_j)/q_{j+1}\rVert<\delta$, that is, when $m/R_j+u/q_{j+1}$ lies, modulo $1$, in the open arc $(-\delta,\delta)$ of length $2\delta$. A progression of spacing $1/R_j$ has between $2\delta R_j-1$ and $2\delta R_j+1$ points in such an arc. For every $j\ge a$ we have $\delta R_j=\delta p^{2j+1}\ge\delta p^{2a+1}>1$, so $2\delta R_j-1>\delta R_j$ and $2\delta R_j+1<3\delta R_j$; this includes the first free level $j=a$ and holds for every $u$. Hence $\delta R_jn_j<n_{j+1}<3\delta R_jn_j$, and, since $\prod_{j=a}^{s-1}R_j=q_s/q_a$,
\[
\delta^{s-a}\frac{q_s}{q_a}<n_s<(3\delta)^{s-a}\frac{q_s}{q_a}.
\]

\emph{Upper bound.} An integer $k\in[0,X]$ with $P_p(k)<\delta$ has an admissible residue modulo $q_s$, and each residue class contains at most $\lfloor X/q_s\rfloor+1\le2X/q_s$ integers of $[0,X]$. Hence $N_p\le2n_sX/q_s$ and
\[
\log N_p\le\log X-(s-a)L-a^2\log p+(s-a)\log3+\log2 .
\]

\emph{Lower bound.} Let $Y=\min\bigl(X,\lfloor\delta q_{s+1}/2\rfloor\bigr)$ and let $0\le k<Y$ have an admissible residue modulo $q_s$. Then $k$ satisfies the coordinates $i\le s$; for $i=s+1$, $\lVert k/q_{s+1}\rVert=k/q_{s+1}<\delta/2$; for $i\ge s+2$, $k<X<q_{s+1}$ gives $k/q_i<q_{s+1}/q_{s+2}=p^{-(2s+3)}\le p^{-(2a+1)}<\delta$. So $k$ lies in the ball. Since $\delta R_s>p^{2(s-a)}\ge4$ we have $\delta q_{s+1}/2>2q_s$, hence $Y\ge q_s$ and $[0,Y)$ contains at least $\lfloor Y/q_s\rfloor\ge Y/(2q_s)$ complete periods modulo $q_s$. Moreover $q_{s+1}>X$ gives $Y\ge\delta X/2-1\ge\delta X/4$, so $\log Y\ge\log X-L-2$. Therefore
\[
\log N_p\ge\log\frac{Y}{2q_s}+\log n_s\ge\log X-L-2-(s-a)L-a^2\log p-\log2 .
\]

\emph{Conclusion.} Both bounds equal $\log X-(s-a)L-a^2\log p$ up to $O(L)$ (note $s-a=O(L)$ and $\log X=BL^2+o(1)$). Insert $(s-a)L=L^2\bigl(\sqrt{B/\log p}-1/(2\log p)\bigr)+O(L)$ and $a^2\log p=L^2/(4\log p)+O(L)$:
\begin{align*}
\log N_p&=L^2\Bigl(B-\sqrt{B/\log p}+\frac1{2\log p}-\frac1{4\log p}\Bigr)+O(L)\\
&=\bigl(B-\sqrt{B/\log p}+c_p\bigr)L^2+O(L).\qedhere
\end{align*}
\end{proof}
The formula is proved for fixed $B>c_p$ only. As $B\downarrow c_p$ the exponent $(\sqrt B-\sqrt{c_p})^2$ tends to $0$; $c_pL^2$ is the logarithm of the first nonzero element $q_a$ of the ball up to $O(L)$ (Theorem~\ref{thm:order} for one prime), but no asymptotic is claimed at $B=c_p$. For $S=\{2,3\}$ and $\max(c_2,c_3)<B<x_S$ the diagonal contribution $(2X+1)/(N_2N_3)$ to the collision energy of Proposition~\ref{prop:collision} below diverges, which bounds the reach of that criterion \cite{PSM}.

\begin{theorem}[Finite prime families]\label{thm:finite}
Let $p_1,\dots,p_s$ be distinct primes, $s\ge2$, and for each $j$ let $Q_{j,1}<Q_{j,2}<\cdots$ be powers of $p_j$ (for the chains here $Q_{j,n}=p_j^{n^2}$). Assume (H1) the logarithmic gap to the next level of the same chain exceeds $\sqrt{\log Q}$ at every large level $Q$, and (H2) for every $A>0$ only finitely many triples of levels from three distinct chains satisfy
\[
\log Q_{\max}-\log Q_{\min}\le A\log^2\bigl(2+\sqrt{\log Q_{\min}}\bigr).
\]
Then $\mathrm{DD}(\{p_1,\dots,p_s\})$ holds and the continuous character parameters of the joint metric form $\bigoplus_j\Z[1/p_j]/\Z$. For $s=2$, (H2) is vacuous.
\end{theorem}
\begin{proof}[Outline; full proof in {\cite[Section on finite prime families]{PSM}}]
Weight the integers $[0,X]$ by random normalized window kernels of the form $w_D(t)=(1-D^2t^2)_+^2$, one for each chain, so that the Fourier coefficients of the product are nonnegative. A Fej\'er-kernel bound gives $\nu_X\{\nrm{t}\le 1/X\}=O(1)$ for the convolved spectral measure $\nu_X$ \emph{provided} the loss from each period (or close pair of periods) is summable: this is where (H1) and (H2) enter, together with a two-term separation lemma that comes from Matveev's lower bound for linear forms in logarithms \cite{Matveev}. Cauchy--Schwarz turns this into an additive-energy bound, hence into $|V_X|\ge cX^{s-1}$ for the set $V_X$ of difference vectors, hence into a finite cover of $\Z^{s-1}$ by translates of a small ball, i.e.\ total boundedness of the quotient of $\prod X_j$ by the closed diagonal. The quotient is compact, its characters vanish by independence of the primary components \cite[Theorem~4.4]{ABM}, so it is trivial.
\end{proof}

\begin{corollary}[Pairs]\label{cor:pair}
$\mathrm{DD}(\{p,q\})$ holds for all distinct primes $p,q$. Hence $g_{\{p,q\}}(\delta)=p^{a_p(\delta)^2}q^{a_q(\delta)^2}$.
\end{corollary}
\begin{proof}
For $Q=p^{n^2}$ the next gap is $(2n+1)\log p>\sqrt{\log Q}$ since $2\sqrt{\log2}>1$; apply Theorem~\ref{thm:finite} with $s=2$, then Theorem~\ref{thm:gcd}.
\end{proof}

\begin{theorem}[Residue independence \cite{PSM}]\label{thm:residues}
Assume $\mathrm{DD}(S)$, let $\delta>0$ and let $N_p\ge1$ be integers ($p\in S$). Let $R_p\subseteq\Z/p^{N_p}\Z$ be the set of residues of the elements of the one-prime ball $\{k:P_p(k)<\delta\}$. Then the image of $\{k:P_S(k)<\delta\}$ under $\Z\to\prod_{p\in S}\Z/p^{N_p}\Z$ is exactly $\prod_{p\in S}R_p$. In particular this holds for every pair of primes.
\end{theorem}
\begin{proof}
The image lies in the product because $P_S\ge P_p$. Conversely take representatives $k_p$ with $P_p(k_p)<\delta$, choose $t_p$ with $t_p^2\ge N_p$ and $\varepsilon$ smaller than $\delta-P_p(k_p)$ and $p^{-t_p^2}$, and use $\mathrm{DD}(S)$ to find $k$ with $P_p(k-k_p)<\varepsilon$ for all $p$. The coordinate at $t_p$ has norm $<p^{-t_p^2}$, hence vanishes, so $k\equiv k_p\pmod{p^{N_p}}$, and subadditivity gives $P_p(k)<\delta$.
\end{proof}

\subsection*{Reduction of density to two-block statements}
For disjoint finite sets of primes $A,B$ let $\mathrm{JA}(A,B)$ (\emph{joint approximation}) be the statement: for every $\varepsilon>0$ there is $m\in\Z$ with $P_p(m-1)<\varepsilon$ for $p\in A$ and $P_q(m)<\varepsilon$ for $q\in B$.

\begin{proposition}[Block form of density \cite{PSM}]\label{prop:blocks}
(a)~If $\mathrm{DD}(A)$, $\mathrm{DD}(B)$ and $\mathrm{JA}(A,B)$ hold, then $\mathrm{DD}(A\cup B)$ holds. (b)~If $A\cap B=\emptyset$ and $\mathrm{DD}(A\cup B)$ holds, then $\mathrm{JA}(A,B)$ holds. (c)~Consequently, for distinct primes $p_1,\dots,p_s$, $\mathrm{DD}(\{p_1,\dots,p_s\})$ holds if and only if $\mathrm{JA}(\{p_i\},\{p_{i+1},\dots,p_s\})$ holds for $1\le i<s$.
\end{proposition}
\begin{proof}
(a) Given targets $t_p$, choose $a,b$ with $P_p(a-t_p)<\varepsilon/4$ on $A$ and $P_q(b-t_q)<\varepsilon/4$ on $B$, put $M=|a|+|b|+1$, take $m$ from $\mathrm{JA}(A,B)$ with accuracy $\varepsilon/(4M)$ and $k=ma+(1-m)b$. Then $k-t_p=(a-t_p)+(b-a)(1-m)$ on $A$ and $k-t_q=(b-t_q)+(a-b)m$ on $B$, so subadditivity gives errors $<\varepsilon$. (b) Take the targets $1$ on $A$ and $0$ on $B$. (c) $\mathrm{DD}$ of a single prime is trivial; apply (a) and (b) repeatedly.
\end{proof}

\begin{theorem}[Conditional block splitting and descent \cite{PSM}]\label{thm:split}
Assume $\mathrm{JA}(A,B)$. If $x\in\T=\R/\Z$ and $C\ge0$ satisfy $\nrm{mx}\le C\,P_{A\cup B}(m)$ for all $m\in\Z$, there is $y\in\T$ with $\nrm{my}\le C\,P_A(m)$ and $\nrm{m(x-y)}\le C\,P_B(m)$ for all $m$. Consequently the continuous character parameters satisfy $H_{A\cup B}=H_A+H_B$, and if $x\in H_{A\cup B}$ is irrational then $H_A$ or $H_B$ contains an irrational parameter.
\end{theorem}
\begin{proof}
Choose $k_j$ with $P_A(k_j-1)\to0$ and $P_B(k_j)\to0$, and a subsequence with $k_jx\to y$. By subadditivity $P_{A\cup B}(mk_j)\le\max\{P_A(m)+|m|a_j,\,|m|b_j\}$ and similarly for $m(1-k_j)$, with $a_j,b_j\to0$; apply the assumed bound and let $j\to\infty$. A sum of two rational parameters is rational, which gives descent.
\end{proof}

\begin{remark}
Pairwise density does not by itself give triple density: if $1,\alpha,\beta$ are rationally independent, the rotation coordinates $\alpha,\beta,\alpha+\beta$ have dense integer orbits in every two coordinates (Kronecker), but the triple lies on the subgroup $z=x+y$. Proposition~\ref{prop:blocks}(c) shows that for three primes the missing ingredient is exactly the pair of statements $\mathrm{JA}(\{q\},\{r\})$ (true, by Corollary~\ref{cor:pair}) and $\mathrm{JA}(\{p\},\{q,r\})$.
\end{remark}

\begin{theorem}[Modified chains, upper faces; \cite{PSM}]\label{thm:modified}
(a)~If the levels $5^{n^2}$ are thinned by deleting every index $n$ for which $n^2\log5$ is within $\log^3(2+n)$ of a square-log level of $2$ or $3$, the diagonal is dense in $X_2\times X_3\times X_5^*$ and the joint character group is $\Z[1/30]/\Z$; the deleted indices up to $N$ number $O(N^{1-\eta})$ for some $\eta>0$. The same holds for the levels $5^{\lfloor\lambda n^2\rfloor}$ for Lebesgue-almost every $\lambda\in[1,2]$.
(b)~For the original chains at $2,3,5$ the closure of the norm image $\{(P_2(k),P_3(k),P_5(k))\}$ contains every point of $[0,1/2]^3$ having at least one coordinate equal to $1/2$.
\end{theorem}
\begin{proof}
(a) Lemma on near pairs of square levels (via Matveev) shows the deleted set is sparse; the deletion makes (H2) hold for the thinned chain, and Theorem~\ref{thm:finite} applies. For almost every $\lambda$, Borel--Cantelli gives (H2). (b) Combine Corollary~\ref{cor:pair} for two primes with an integer indivisible by the third prime in a two-prime ball \cite[Theorem on upper faces]{PSM}.
\end{proof}

\emph{Not reproduced here.} Part~(a) extends to all primes: \cite{PSM} proves (Theorems ``Density-one thinning for all primes'' and ``Independent tilts for all primes'', Section ``Diagonal density for modified three-prime chains'' and its continuation) that after deleting a density-zero set of indices, or for almost every independent choice of exponent tilts, the diagonal is dense in the countable product of the completions with continuous parameter group $\mathbb Q/\mathbb Z$; the same article also gives criteria for radial approach to the origin (Section ``Directions of approach to the origin'').

The case of the original chains at $2,3,5$ requires (H2) for $Q=2^{n^2},3^{m^2},5^{\ell^2}$; it is the subject of Sections~\ref{sec:triples}--\ref{sec:transference}.

\section{Shifted targets and exact certificates \cite{TP,Cert}}\label{sec:shifted}
The \emph{shifted unit target} problem asks whether for every $r>0$ there is $k\in\Z$ with $P_2(k-1)<r$ and $P_3(k)<r$, $P_5(k)<r$. Put $D(k)=\max\{P_2(k-1),P_3(k),P_5(k)\}$.

\begin{theorem}[\cite{Cert}; computer-assisted, exact arithmetic]\label{thm:cert}
The integer of least absolute value with $D(k)<1/57$ is unique and equals $k_*=-14057403874393228150222683135$; $D(k_*)\approx0.01743851492$, attained at the prime $5$. The integer $h=3914458306129929505181663745$ satisfies $D(h)=21611019521/1099511627776<1/50$ and is the unique integer of least absolute value at radius $1/50$; every $k$ with $|k|\le2h$ has $D(k)\ge\frac{99}{100}D(h)$. In particular, doubling the height does not always allow a one-percent reduction of the error.
\end{theorem}
\begin{proof}
For a rational radius $r$ and a height bound $X$, each prime and each square modulus $q$ contributes disjoint integer bands around the multiples of $q$ shifted by the target; moduli $q>(X+1)/r$ impose no condition. Intersect the bands exactly (integer interval arithmetic and the Chinese remainder theorem) \cite{Cert}.
\end{proof}

\begin{proposition}[Finite collision criterion for two primes \cite{PSM}; exact counting]\label{prop:collision}
Let $0<r<1/2$, let $X\ge1$ be an integer, $A=\{k\in[0,X]:P_3(k)<r\}$ and $B'=\{k\in[0,X]:P_2(k)<r\}$. Let $E$ be the number of quadruples $(a,b,a',b')\in A\times B'\times A\times B'$ with $a-b=a'-b'$, and $L=\lceil(|A||B'|)^2/E\rceil$. Then for every integer $t$ with $|t|\le2L-2X-2$ there is $k\in\Z$ with $|k|\le X$, $P_3(k)<2r$ and $P_2(k-t)<2r$.
\end{proposition}
\begin{proof}
By Cauchy--Schwarz the difference set $A-B'$ has at least $L$ elements. If $|t|\le2L-2X-2$, the sets $A-B'$ and $(A-B')+t$ lie in an integer interval of size $2X+1+|t|<2L$, so they intersect: $t=(a'-b')-(a-b)$ with $a,a'\in A$, $b,b'\in B'$. Take $k=a'-a$; then $|k|\le X$, $P_3(k)<2r$ by subadditivity, and $k-t=b'-b$ gives $P_2(k-t)<2r$.
\end{proof}
For $r=1/20$ and $X=10^{12}$, exact counting gives $|A|=48511238$, $|B'|=5912303$, $E=57992347830509656$, hence $L=1418493632083$, so every integer target $t$ with $|t|\le836987264164$ is reached with height at most $10^{12}$ and radius $1/10$. For $r=1/40$ and $X=10^{15}$, exact pair counting gives $|A|=1647676973$, $|B'|=11058338$, $E=317187602218588562$ and, by the criterion, signed witnesses of height at most $10^{15}$ and radius $1/20$ for every target with $|t|\le93329802745946$ \cite{PSM}. These are computer-assisted statements with exact integer counts. The counts, the energies and the target ranges of both examples were recomputed exactly by the program \texttt{crt\_collision\_certificate.py} of the research archive (an exact sorted CRT window of residues for the two primes, combined with an exact residue recursion for the autocorrelations $r_A(h)$, $r_B(h)$, so that $E=|A||B'|+2\sum_{h>0}r_A(h)r_B(h)$); each example was run with two different prefix levels of the CRT window, giving identical output. The program, its helper and the four outputs, with the commands and SHA-256 checksums, are in the folder \texttt{TVGplus\_collision\_certificates} of the repository \href{https://github.com/irinayar/MyPseudotopology-Lean}{\texttt{irinayar/MyPseudotopology-Lean}}, commit \href{https://github.com/irinayar/MyPseudotopology-Lean/commit/25f9111bb68dbe4e4a02eade7318978ae9c8a41c}{\texttt{25f9111}}. They concern two primes, where density is unconditional (Corollary~\ref{cor:pair}); they give explicit heights. A normalized energy bound below $2$ by a fixed margin, at heights of the right order for all small radii, would give a uniform signed height bound; that estimate is open.

The ordered interval/CRT search of \cite{TP} certifies the signed minimum at radius $1/48$, stabilization of the anchored minima at $1/27$, two successive one-percent reductions within doubled height ending at $1/50$, and, with Theorem~\ref{thm:cert}, the third reduction (to $1/57$) at greater height. \cite{TP} also shows that, with an adaptive Fourier window, $\mathrm{DD}(\{2,3,5\})$ reduces to a \emph{bounded-coefficient finiteness} condition on near-resonant integer vectors of expanding groups of square levels; this is the origin of the objects studied next.

\section{Close triples and Fourier loss \cite{TPP}}\label{sec:triples}
In the proof of Theorem~\ref{thm:finite}, each period $Q$ of a chain contributes to the normalized convolution of window kernels a factor $f\ge1$; $f-1$ is the \emph{loss} at $Q$. Three periods of distinct chains within logarithmic distance $O(\log^2\sqrt{\log Q})$ can produce a resonance.

\begin{definition}[Close triple]
Let $W(n)=(1+\lfloor\log_2n\rfloor)^2\log2$. A \emph{close triple} is a triple of periods $(2^{n^2},3^{m^2},5^{\ell^2})$ with $n\ge32$, whose logarithms $n^2\log2$, $m^2\log3$, $\ell^2\log5$ lie within $W(n)$ of one another, with no other period of the three chains between its smallest and largest member. Write $Q_1<Q_2<Q_3$ for the periods, $x=\log(Q_2/Q_1)$ and $t=\sqrt{\log Q_1}$. An integer vector $(a,b,c)$ is \emph{near-resonant} for the triple if $a\ne0$ and $|a+bQ_1/Q_2+cQ_1/Q_3|\le e^{-t/2}$.
\end{definition}

\begin{theorem}[Census and loss; computer-assisted \cite{TPP,TPC}]\label{thm:census}
(a)~For $32\le n<2^{61}$ the explicit window has exactly $38$ close triples, listed in Table~\ref{tab:census}; the largest is $(n,m,\ell)=(39268,31191,25770)$. (Two independent computations: a certified continued-fraction sieve for $n\le10^{40}$ \cite{TPP}, and an enumeration of the integer plane normals for $n<2^{61}$ \cite{TPC}, in which the lattice steps use exact integer and rational arithmetic and the final decisions are made by high-precision decimal arithmetic (not interval arithmetic) with margins far above the rounding error; the enumeration was repeated at two precisions with identical output.) That there are no further close triples for $2^{61}\le n\le5\cdot10^{1805}$ is a separate statement, which depends on Theorem~\ref{thm:exh}.
(b)~Every near-resonant vector of every one of these triples has a coordinate of absolute value at least $650$. The value $650$ is attained only at $n=35$, whose smallest near-resonant vector is $(-66,650,553)$; for every other triple the bound is at least $2500$ \cite{TPP}.
(c)~The loss at each of these triples is estimated numerically to be at most $3\cdot10^{-47}$, and the total loss at all of them at most $6\cdot10^{-47}$. These are reported numerical estimates, obtained in double precision with a tail estimate; they are not outward-rounded interval bounds and are not claimed as rigorous certified upper bounds.
\end{theorem}
\begin{proof}[Sketch]
(a) is the two enumerations cited. For (b), a first-gap lemma (an elementary inequality: if $a\ne0$ and $|a+be^{-x}+ce^{-y}|\le1/2$ with $0<x\le y$, then $\max(|b|,|c|)\ge e^x/4$; formalized in Lean, Section~\ref{sec:lean}) is combined with an exact lattice enumeration in rational arithmetic and, for $n\le58$, a direct search. For (c), near-resonant vectors lie on one primitive integer line with generator $\gamma$ and the three-level mass is $\le C|a_0b_0c_0|^{-4}$ for the coordinates of $\gamma$; a numerical tail estimate (double precision, tail beyond $4000$ bounded by Stirling's formula below $10^{-98}$) gives the constants \cite{TPP}. These constants are numerical upper bounds, not outward-rounded interval enclosures.
\end{proof}

\begin{table}[h]
\centering\scriptsize\setlength{\tabcolsep}{3pt}
\begin{tabular}{rrrrrrrrrrrrr}
$n$&32&34&35&38&43&44&49&50&58&64&67&73\\
$m$&25&27&28&30&34&35&39&40&46&51&53&58\\
$\ell$&21&22&23&25&28&29&32&33&38&42&44&48\\\hline
$n$&87&93&102&116&131&137&160&166&189&195&224&253\\
$m$&69&74&81&92&104&109&127&132&150&155&178&201\\
$\ell$&57&61&67&76&86&90&105&109&124&128&147&166\\\hline
$n$&282&326&355&384&413&739&768&1123&2144&2499&2883&3267\\
$m$&224&259&282&305&328&587&610&892&1703&1985&2290&2595\\
$\ell$&185&214&233&252&271&485&504&737&1407&1640&1892&2144\\\hline
$n$&5766&39268\\
$m$&4580&31191\\
$\ell$&3784&25770
\end{tabular}
\caption{The $38$ close triples $(n,m,\ell)$ of the explicit window with $32\le n<2^{61}$ (complete for $n<2^{61}$ by the plane-normal enumeration of Theorem~\ref{thm:census}(a); completeness for $n\le5\cdot10^{1805}$ additionally rests on the exclusion for $10^{17}\le n\le N_K$ in Theorem~\ref{thm:exh}(b), hence on Theorem~\ref{thm:exh}(a)).}\label{tab:census}
\end{table}

Larger windows give larger lists, finite in the range $n\le5\cdot10^{1805}$ \cite{TPC}. Call a triple \emph{$A$-close} ($A\ge1$) if its logarithmic diameter is at most $A\,W(n)$, $n\ge32$, and no other period lies between its smallest and largest member. The plane-normal enumeration of Theorem~\ref{thm:census}(a), with $W(n)$ replaced by $A\,W(n)$, gives (computer-assisted; for $n\le5\cdot10^{1805}$ the $A$-close triples are exactly those counted, and none has $n$ beyond the last column; this is a statement about that finite range):
\begin{center}\small
\begin{tabular}{rrr}
$A$ & number of $A$-close triples & largest $n$\\\hline
1 & 38 & 39\,268\\
2 & 161 & 114\,921\\
5 & 758 & 3\,154\,435\\
10 & 2\,058 & 17\,311\,566\\
100 & 39\,856 & 7\,103\,726\,985
\end{tabular}
\end{center}
These finite-range lists contain the data relevant to hypothesis (H2) of Theorem~\ref{thm:finite} for $A\le100$ and $n\le5\cdot10^{1805}$; they do not settle (H2), which concerns every $A>0$ and all $n$.

\emph{Not reproduced here.} The generator lemma (near-resonant vectors lie on one primitive integer line, with three-level mass at most $C|a_0b_0c_0|^{-4}$ in the coordinates of the generator) and the full proofs of the first-gap lemma and of the lattice certificate are in the sections ``Lower bounds for near-resonant generators'' and ``Close triples in dyadic blocks'' of \cite{TPP}; the appendix ``The size of a near-resonant generator, and rank-two blocks'' of \cite{TPP} shows that the cumulative loss is $O(\log\log\log X)$ under a polynomial lower bound for $|h\cdot v|$ and reduces such a bound to a transcendence measure for a quartic in $\log2,\log3,\log5$.

\begin{theorem}[Cumulative loss with annulling windows \cite{TPP}]\label{thm:annul}
Fix a support radius $R\in(0,1/4]$ and put $B=\lceil3/(4R)\rceil-1$. At one period of every close triple having no near-resonant vector with all coordinates $\le B$, replace the window by its convolution with a uniform arc of radius $1/(2W)$, $W>B$ the largest coordinate of the generator (the Fourier transform of the arc vanishes at the nonzero multiples of $W$, which annuls the kernel along the generator). The loss at such a triple is then $O(e^{-ct})$. The remaining ``$B$-small'' triples number $O(1)$ per dyadic block of $n$, so for every $X$
\[
\sum_{Q_1\le X}(f_1-1)\le C_1+(\beta-1)N_B(X),\qquad N_B(X)=O(\log\log X),
\]
where $\beta$ is the window constant and $N_B(X)$ the number of $B$-small close triples with $Q_1\le X$. The cumulative loss is therefore bounded if only finitely many close triples are $B$-small. By Theorem~\ref{thm:census}(b), $N_B(X)=0$ for $B\le649$ when $\log X\le6\cdot10^{79}$.
\end{theorem}
\begin{proof}[Sketch]
The count of $B$-small triples uses a Pick-type lemma for non-collinear lattice points in the plane spanned by the triples of a dyadic block, and an affine-string proposition for collinear ones \cite{TPP}. This theorem concerns losses at close triples only; it is not itself a density theorem, because the averaged transfer lemma of \cite{PSM} is stated for the unmodified window.
\end{proof}

\section{Transference, the exponent, and conditional density}\label{sec:transference}
Let $\alpha=\sqrt{\log2/\log3}$, $\beta_0=\sqrt{\log2/\log5}$ and $v=(1,\alpha,\beta_0)$. A close triple $(n,m,\ell)$ has $|m-\alpha n|,\ |\ell-\beta_0n|\le C\log^2(2+n)/n$, because $|m^2\log3-n^2\log2|\le D$ gives $|m\sqrt{\log3}-n\sqrt{\log2}|\le D/(n\sqrt{\log2})$.

\begin{definition}[$(\mathrm H_J)$]
For a real $J\ge0$ there is $c>0$ with $|h\cdot v|\ge c\,\nrm{h}_\infty^{-J}$ for every nonzero $h\in\Z^3$. (The \emph{irrationality exponent} of the pair $(\alpha,\beta_0)$ for linear forms is the infimum of the $J$ for which $(\mathrm H_J)$ holds; Dirichlet's box principle gives $J\ge2$ and almost every pair has exponent $2$.)
\end{definition}

\begin{lemma}[Pigeonhole transference]\label{lem:pigeon}
Let $n\ge5$, $M=\lceil\sqrt{3n}\rceil$, $z=(n,m,\ell)$ with $0\le m,\ell\le n$. There is a nonzero $h\in\Z^3$ with $\nrm{h}_\infty\le M$ and $h\cdot z=0$. If $|m-\alpha n|\le\delta$ and $|\ell-\beta_0n|\le\delta$, then $n|h\cdot v|\le2M\delta$.
\end{lemma}
\begin{proof}
The $(M+1)^3$ vectors $x\in\{0,\dots,M\}^3$ have values $x\cdot z\in[0,3Mn]$, and $(M+1)^3>3Mn+1$ because $M^2\ge3n$. Two distinct $x$ with equal value differ by the required $h$. Next, $h\cdot z=0$ gives $n(h\cdot v)=-h_2(m-\alpha n)-h_3(\ell-\beta_0n)$, whence $n|h\cdot v|\le(|h_2|+|h_3|)\delta\le2M\delta$. (Both steps are formalized in Lean: \texttt{TPP.exists\_orthogonal}, \texttt{TPP.hv\_bound}.)
\end{proof}

\begin{theorem}[Finiteness of close triples under $(\mathrm H_J)$, $J<3$]\label{thm:transf}
Assume $(\mathrm H_J)$ with $0\le J<3$. Then every integer triple $(n,m,\ell)$ with $n\ge15$ and $|m-\alpha n|,|\ell-\beta_0n|\le\delta\le1$ has $\delta\ge c_1n^{-(J-1)/2}$. (The conditions $n\ge15$ and $\delta\le1$ give $0\le m,\ell\le n$, as Lemma~\ref{lem:pigeon} requires, since $\alpha,\beta_0<0.8$.) Consequently, for every $A>0$ only finitely many triples of periods $2^{n^2},3^{m^2},5^{\ell^2}$ satisfy $\log Q_{\max}-\log Q_{\min}\le A\log^2(2+\sqrt{\log Q_{\min}})$; that is, (H2) holds for the chains at $2,3,5$.
\end{theorem}
\begin{proof}
By Lemma~\ref{lem:pigeon} and $(\mathrm H_J)$, $c(2\sqrt n)^{-J}\le|h\cdot v|\le 2M\delta/n\le4\delta/\sqrt n$ (here $M\le2\sqrt n$), so $\delta\ge c_1n^{-(J-1)/2}$. If the logarithmic diameter is at most $A\log^2(2+\sqrt{\log Q_{\min}})\le C_A\log^2(2+n)$, then $\delta\le C\log^2(2+n)/n$, so $n^{(3-J)/2}\le C'\log^2(2+n)$, which bounds $n$, and $m,\ell$ are comparable to $n$.
\end{proof}

\begin{corollary}[Conditional density]\label{cor:conditional}
Under $(\mathrm H_J)$, $J<3$, $\mathrm{DD}(\{2,3,5\})$ holds, and the continuous character parameters of the joint metric form $\Z[1/30]/\Z$.
\end{corollary}
\begin{proof}
(H1) holds for the chains $p^{n^2}$ (Corollary~\ref{cor:pair}); (H2) is Theorem~\ref{thm:transf}; apply Theorem~\ref{thm:finite} with $s=3$.
\end{proof}

\begin{remark}
The exponent $3$ is the natural barrier of this route: a simultaneous approximation of exponent $1$ forces a linear form of exponent $3$ (Khintchine's transference \cite{Cassels,Schmidt}). Reducing $h\cdot v$ to a quartic in $\log2,\log3,\log5$ and using a transcendence measure $|P_h|\ge c\,m^{-K}$, $K\ge0$, of Baker type \cite{Matveev} would give $(\mathrm H_J)$ with $J=3+K\ge3$ (the bound $(\mathrm H_J)$ becomes weaker as $J$ grows); so this route does not establish $(\mathrm H_J)$ for any $J<3$, and no explicit $K$ is derived here. Heuristically the expected number of $h$ with $\nrm{h}\sim m$ and $|h\cdot v|\le m^{-J}$ is of order $m^{1-J}$, summable for $J>2$, so $(\mathrm H_J)$ for every $J>2$ is expected but not proved.
\end{remark}

\subsection*{Any three primes}
Nothing in this section is special to $2,3,5$ except numerical data. For primes $p<q<r$ put $\alpha=\sqrt{\log p/\log q}$, $\beta=\sqrt{\log p/\log r}$ and $\psi(n)=\max(\nrm{n\alpha},\nrm{n\beta})$. The squares enter through the factorization $m^2\log q-n^2\log p=(m\sqrt{\log q}-n\sqrt{\log p})(m\sqrt{\log q}+n\sqrt{\log p})$, whose second factor is of size $n$: three periods $p^{n^2},q^{m^2},r^{\ell^2}$ are close exactly when the integer point $(n,m,\ell)$ lies within $O(\log^2n/n)$ of the ray $\R\,(1/\sqrt{\log p},1/\sqrt{\log q},1/\sqrt{\log r})$.

\begin{theorem}[Exact form of the hypothesis of Theorem~\ref{thm:finite}, \cite{TPC}]\label{thm:anythree}
For any primes $p<q<r$ the chains $p^{n^2},q^{m^2},r^{\ell^2}$ satisfy (H1), and (H2) holds for them if and only if
\[
\mathrm{(S)}\qquad n\,\psi(n)/\log^2n\to\infty\quad(n\to\infty).
\]
Moreover: (a) $(\mathrm H_J)$ for $(1,\alpha,\beta)$ with some $J<3$ implies $\mathrm{(S)}$; (b) $\mathrm{(S)}$ implies that $1/\sqrt{\log p},1/\sqrt{\log q},1/\sqrt{\log r}$ are linearly independent over $\mathbb Q$, equivalently that $Q_h(\log p,\log q,\log r)\ne0$ for all nonzero $h\in\Z^3$, with $Q_h(x,y,z)=(h_0^2yz-h_1^2xz-h_2^2xy)^2-4h_1^2h_2^2x^2yz$; (c) $\mathrm{(S)}$ holds for Lebesgue-almost every real pair $(\alpha,\beta)\in(0,1)^2$ (a statement about real parameters; it says nothing about a given triple of primes). Consequently, for a finite set $\mathcal S$ of at least three primes, $\mathrm{DD}(\mathcal S)$ holds if $\mathrm{(S)}$ holds for every three-element subset of $\mathcal S$; only triples matter.
\end{theorem}
\begin{proof}[Outline; full proof in \cite{TPC}]
A triple of levels of diameter $D$ gives $|m-\alpha n|\le D/(n\sqrt{\log p\log q})$ and the analogue for $\ell$, and $D\le A\log^2(2+\sqrt{\log Q_{\min}})$ means $D\ll\log^2n$; conversely the nearest integers to $\alpha n,\beta n$ give a triple of diameter $\ll n\psi(n)$ when $\psi(n)\ll\log^2n/n$. (a) is Theorem~\ref{thm:transf} with $Z=n+1$ in Lemma~\ref{lem:pigeon}. (b): a relation $h\cdot(1,\alpha,\beta)=0$ gives a rank-two lattice in the plane $h^\perp$ avoiding the line $\R(1,\alpha,\beta)$, and Dirichlet's theorem in that plane yields infinitely many $n$ with $n\psi(n)$ bounded; $Q_h$ is the product of the four numbers $h_0\pm h_1\alpha\pm h_2\beta$ times $y^2z^2$. (c) is Borel--Cantelli, since $\sum\log^4n/n^2<\infty$. The statement for $\mathcal S$ follows because (H2) involves three distinct chains only.
\end{proof}
Thus (S) is necessary and sufficient for the \emph{hypothesis} of the criterion; it is not known to be necessary for $\mathrm{DD}$ itself. By (b), a necessary condition is a nonvanishing statement for quartic forms in three logarithms of primes. I know of no theorem excluding these quartic relations for any triple of primes (Baker's theory concerns linear forms, and the algebraic independence of $\log2,\log3$ is open), but I have not made a dedicated literature search; so (S) is not known for any triple of primes, and a failure of the nonvanishing would be an obstruction to the criterion, not a proof that density fails. $(\mathrm H_J)$ with $J<3$ is a stronger sufficient hypothesis than (S) (strictness is not shown). For $2,3,5$ and for six other triples the close triples found for $n\le10^6$ are few (for instance $38,29,32,18,34,23$ for $(2,3,5),(2,3,7),(2,5,7),(3,5,7),(2,3,11),(5,7,11)$, by a double-precision scan, a diagnostic and not a certified enumeration; script and output in the repository of Section~\ref{sec:lean}, commit \href{https://github.com/irinayar/MyPseudotopology-Lean/commit/aa6a9f5257d25b21266bcd8e9b703259e47a518a}{\texttt{aa6a9f5}}, see also \cite{TPC}), as the heuristic predicts.

\begin{theorem}[Exhaustive range; computer-assisted \cite{TPC}]\label{thm:exh}
Let $K=3000$ and $N_K=2^{2K}/3>5\cdot10^{1805}$.
(a)~Every nonzero $h\in\Z^3$ with $\nrm{h}_\infty\le2^K$ satisfies $|h\cdot v|\ge1.1\cdot10^{-4}\nrm{h}_\infty^{-2}$. The enumeration produces a list of $8381$ vectors (up to sign; $8379$ of norm at least $2$), each with $|h\cdot v|\nrm{h}^2_\infty\le1$; the list contains \emph{every} vector with $|h\cdot v|\nrm{h}^2_\infty\le1/4$, and it is not claimed to contain every vector with product $\le1$ (the count $8381$ is a list count, not a count of all such vectors); the exponent $-\log|h\cdot v|/\log\nrm{h}$ is at most $2.27$ for those with $\nrm{h}\ge10^6$.
(b)~For $10^{17}\le n\le N_K$ every integer triple $(n,m,\ell)$ has logarithmic diameter greater than $9\cdot10^{-6}\sqrt n$. In particular the explicit window has no close triple with $10^{17}\le n\le N_K$, and the $38$ triples of Theorem~\ref{thm:census} are all the close triples with $n\le N_K$.
\end{theorem}
\begin{proof}[Method]
(a) \emph{Completeness.} Let $h\ne0$ with $\nrm{h}\le2^K$ and $|h\cdot v|\nrm{h}^2\le1/4$, let $k=\max(1,\lceil\log_2\nrm{h}\rceil)\le K$ and $H=2^k$. Then $\nrm{h}\le H<2\nrm{h}$ (or $\nrm{h}=1$, $H=2$), so $|h\cdot v|\le1/(4\nrm{h}^2)\le H^{-2}$ (strict except at the endpoint $\nrm{h}=1$, $H=2$, where $|h\cdot v|\le1/4=H^{-2}$; the weak inequality is all that is used): the vector $h$ satisfies $\nrm{h}\le H$ and $|h\cdot v|\le H^{-2}$ at scale $k$. (The enumeration at scale $k$ is thus required to find the vectors with $|h\cdot v|H^2\le1$ and $\nrm{h}\le H$, not all vectors with $|h\cdot v|\nrm{h}^2\le1$; it may also keep some vectors with product between $1/4$ and $1$, so the listing is a superset of the vectors with product $\le1/4$ and the list is not claimed complete for product $\le1$.) At scale $k$ put $W=H^3$ and $r_i=\mathrm{round}(Wv_i)$ ($r_0=W$). The vector $h$ corresponds to the vector $(h,\sum_ih_ir_i)$ of the lattice in $\Z^4$ generated by $(e_i,r_i)$, whose last coordinate has absolute value at most $W|h\cdot v|+\sum_i|h_i||Wv_i-r_i|\le H+2\cdot0.5001\,H<2.1H$ (the term $i=0$ vanishes); its squared norm is at most $3H^2+4.41H^2<10H^2$, so the radius $10H^2$ used by the program has ample room. After LLL reduction all lattice vectors of squared norm $\le10H^2$ are enumerated exactly (Fincke--Pohst, integer arithmetic), so every such $h$ is found. The numerical input is certified by interval arithmetic: $\log2,\log3,\log5$, hence $v_1=\sqrt{\log2/\log3}$ and $v_2=\sqrt{\log2/\log5}$, are enclosed by integer fixed-point intervals with $12000$ fractional bits (from the series $2\,\mathrm{artanh}(1/m)$, with directed rounding); at every scale it is verified that $|H^3v_i-\mathrm{round}(H^3v_i)|\le0.5001$ for the true $v_i$, which is the rounding bound used above; a vector with $\nrm{h}\le H$ is kept whenever the rigorous lower bound of $|h\cdot v|H^2$ is at most $1$. A second pass encloses $h\cdot v$ for every listed vector and confirms that the interval excludes $0$ and that $|h\cdot v|\nrm{h}^2\ge1.1\cdot10^{-4}$ and the exponent bound $2.27$ hold (scripts \texttt{exhaustive\_hv\_iv.py}, \texttt{certify\_hv\_intervals.py}). No decimal or floating-point comparison enters these decisions. What is not machine-certified is the correctness of the programs themselves (LLL, Fincke--Pohst), which is guarded by cross-checks: a direct search for $\nrm{h}\le2048$ and an independent compiled C\# scan for $\nrm{h}\le65536$ find the same vectors. (b) Apply Lemma~\ref{lem:pigeon} and (a) with $M=\lceil\sqrt{3n}\rceil$; since $n\le N_K=2^{2K}/3$ gives $\sqrt{3n}\le2^K$ and $2^K$ is an integer, $M\le2^K$. For $n\ge10^{17}$, $M\le1.0001\sqrt{3n}$, so $\delta\ge1.1\cdot10^{-4}\,n/(2M^3)\ge1.058\cdot10^{-5}/\sqrt n\ge1.05\cdot10^{-5}/\sqrt n$, and the diameter is at least $\delta n/1.15\ge9\cdot10^{-6}\sqrt n$, which exceeds $W(n)$ for $n\ge10^{17}$. The inequality $c\,n\le2M^3\delta$ behind this step is formalized in Lean (\texttt{TPP.delta\_lower}).
\end{proof}
The theorem does not prove $(\mathrm H_J)$: whether an exceptional $h$ beyond $2^{3000}$ exists depends on digits of $v$ that are not computed, and any proof must use the arithmetic of $\log2,\log3,\log5$.

\section{Formal verification}\label{sec:lean}
Selected statements were checked in the Lean~4 theorem prover \cite{Lean4} with the Mathlib library \cite{Mathlib}; the sources are in the repository \href{https://github.com/irinayar/MyPseudotopology-Lean}{\texttt{irinayar/MyPseudotopology-Lean}}. A Lean proof verifies its formal statement under its hypotheses; the correspondence with the statements of this article needs mathematical review.
\begin{itemize}
\item \emph{Results of \cite{PSM} used in Sections~\ref{sec:psm}--\ref{sec:shifted}} (modules \texttt{TVGPlus*} and \texttt{TVGShiftedEnergy}, commits \href{https://github.com/irinayar/MyPseudotopology-Lean/commit/bf0f3b37b5aede520ebb9c45913afacc36aab2f1}{\texttt{bf0f3b3}} and \href{https://github.com/irinayar/MyPseudotopology-Lean/commit/c03586bd7bc999a4f13399c7ef2110f71ed59b94}{\texttt{c03586b}}): the explicit upper bound of Theorem~\ref{thm:upper} (\texttt{TVGPlus.explicit\_upper}); the logarithmic order of Theorem~\ref{thm:order} in the $\delta_0$-formulation of the $\liminf$ and $\limsup$ bounds (\texttt{uS\_lower}, \texttt{uS\_upper}, \texttt{cS\_le\_xS}) and its exact one-prime case (\texttt{xS\_singleton}, \texttt{uS\_singleton}); the gcd under diagonal density (\texttt{gcd\_iff}) and residue independence under diagonal density (\texttt{residues}; the nontrivial inclusion), both with $\mathrm{DD}$ as a hypothesis, as in the article; the block form of density (\texttt{DD\_union}, \texttt{JAblock\_of\_DD}, \texttt{DD\_insert\_iff}; the iterated form of Proposition~\ref{prop:blocks}(c) follows by induction and is not a separate declaration); the splitting of a continuous character under joint approximation, which is the first assertion of Theorem~\ref{thm:split} (\texttt{MixedPrime.split\_of\_joint}, module \texttt{MixedPrimeSplit}, commit \href{https://github.com/irinayar/MyPseudotopology-Lean/commit/2a633b4}{\texttt{2a633b4}}; the identity $H_{A\cup B}=H_A+H_B$ and the descent statement are not separate declarations); and the finite collision criterion of Proposition~\ref{prop:collision} (\texttt{ShiftedEnergy.energy\_criterion}, in the form $|t|+(2X+1)+1\le2L$, with the arithmetic of the first example in \texttt{energy\_arithmetic}; the counts $|A|,|B'|,E$ are not part of Lean). All these declarations depend only on the standard axioms (\texttt{propext}, \texttt{Classical.choice}, \texttt{Quot.sound}; \texttt{energy\_arithmetic}: \texttt{propext}); other modules of the repository (certificate data) use native evaluation, none of the declarations named here does. The correspondence between each claim and the formal statement, with the differences from the prose, is listed in the file \texttt{docs/TVGplusJoint\_Lean\_correspondence.md} of the repository.
\item \emph{Steps of Sections~\ref{sec:triples}--\ref{sec:transference}} (modules \texttt{TPPQuartic}, \texttt{TPPFirstGap}, \texttt{TPPConv}, \texttt{TPPSep}, \texttt{TPPElim}, \texttt{TPPCross}, \texttt{TPPTransfer}, \texttt{TPPGeneral}, \texttt{TPPTransferJ}, commits \href{https://github.com/irinayar/MyPseudotopology-Lean/commit/15e216c3012889c856d41c70034b8e39542fed0a}{\texttt{15e216c}}, \href{https://github.com/irinayar/MyPseudotopology-Lean/commit/58dcbdb969750deaf7a46086f7b71a7a2bbca2be}{\texttt{58dcbdb}} and \href{https://github.com/irinayar/MyPseudotopology-Lean/commit/b0882c494c26ea6564e5bcd37ba7e8ab691b4714}{\texttt{b0882c4}}): the first-gap lemma, the integrality of near-resonant divisors, the elimination argument producing a primitive generator, the factorization of the quartic in the logarithms (for $2,3,5$ and, in \texttt{TPPGeneral}, for any three primes, with the equivalence of $Q_h=0$ with a linear dependence), the first-large-displacement bound of the normalized convolution, the elementary parts of the two-term separation lemma, the pigeonhole transference with the exclusion inequality and its counting condition, the difference-of-squares step behind $\mathrm{(H2)}\Leftrightarrow\mathrm{(S)}$, the reformulation of near-resonance as $N_\gamma/(Q_2Q_3)$ and the nonvanishing of $N_\gamma$, and the arithmetic of Theorem~\ref{thm:transf}: the bound $\delta\ge\frac{c}{2\cdot4^{J+1}}n^{(1-J)/2}$ from $(\mathrm H_J)$ with $J\ge0$ and the pigeonhole bound, and its incompatibility with $\delta\le C\log^2n/n$ for large $n$ when $J<3$ (the identification of the norm of the pigeonhole vector with the quantity in $(\mathrm H_J)$, and the passage from bounded $n$ to finitely many triples, are not part of Lean). Each of these declarations depends only on the standard axioms (\texttt{propext}, \texttt{Classical.choice}, \texttt{Quot.sound}).
\end{itemize}
Matveev's theorem enters as a hypothesis. Not formalized: the window construction, the proof of the finite-prime density criterion, the one-prime count (Proposition~\ref{prop:count}), the planar Dirichlet and Borel--Cantelli arguments, the numerical certificates and the lattice enumerations. The programs and outputs of the computer-assisted statements (census, exhaustive enumeration, cross-checks) are in the folder \texttt{ThreePrimePlus\_certificates} of the research archive; the same repository contains these scripts, with a README listing the commands and checksums, including the interval-certified ones (\texttt{exhaustive\_hv\_iv.py}, \texttt{certify\_hv\_intervals.py}; commit \href{https://github.com/irinayar/MyPseudotopology-Lean/commit/f1c21989a1379149333f5e3c8a7a050c64d596c2}{\texttt{f1c2198}}), the margin-recording census (commit \href{https://github.com/irinayar/MyPseudotopology-Lean/commit/153b4a6d602c638c1a062b0911aece06cd2409d9}{\texttt{153b4a6}}) and the scan for other primes (commit \href{https://github.com/irinayar/MyPseudotopology-Lean/commit/aa6a9f5257d25b21266bcd8e9b703259e47a518a}{\texttt{aa6a9f5}}). The full listings of the enumeration (about $15$~MB each) are regenerable and are not stored; the README gives the commands and the SHA-256 checksums of the listings produced by the reported runs.

\section{Status and open problems}\label{sec:open}
\emph{Proved in the cited articles or argued here, by hand (subject to the cited hypotheses and theorems).} The unconditional explicit and logarithmic-order bounds for the least witness (Theorems~\ref{thm:upper}, \ref{thm:order}); the one-prime count (Proposition~\ref{prop:count}; checked by hand, not formalized) and the finite collision criterion (Proposition~\ref{prop:collision}; also formalized); pair density; the exact form of the hypothesis of the criterion for any three primes (Theorem~\ref{thm:anythree}; the planar Dirichlet and Borel--Cantelli steps are by hand); residue independence and the block reduction of density; the density criterion for finite families (single-reader audit of the proof; the dual-group identification \cite{ABM} and Matveev's bound \cite{Matveev} are taken from the literature); modified chains; upper faces; the pigeonhole transference and the one-way implication $(\mathrm H_J)\Rightarrow$ finiteness of close triples (Theorem~\ref{thm:transf}); the cumulative loss $O(\log\log X)$ given the generator and block lemmas of \cite{TPP}.

\emph{Checked in Lean.} The statements listed in Section~\ref{sec:lean}; Matveev's theorem, the windows, the proof of the density criterion, the numerics and the enumerations are not.

\emph{Computer-assisted, exact where stated.} The shifted certificates of Theorem~\ref{thm:cert} (exact integer arithmetic); the exact counts of Proposition~\ref{prop:collision} (both examples were recomputed with the program of the research archive at two prefix levels, and the second example was also reproduced by a separate earlier computation by the author; no third party has reproduced them); the census of close triples and the generator bounds (certified interval sieve, plus an independent enumeration by plane normals); the enumeration of Theorem~\ref{thm:exh} (exact integer lattice enumeration with interval-certified numerical input and independent cross-checks; the correctness of the programs is not machine-certified, and no independent reproduction by another author has been made); the loss constants and the tail estimates of \cite{TPP} (numerical estimates in double precision, not outward-rounded interval bounds). The programs and outputs are in the repository of Section~\ref{sec:lean}.

\emph{Open in this article.} (1)~Finiteness of close triples for all $n$. A sufficient condition is $(\mathrm H_J)$ with $J<3$ (Theorem~\ref{thm:transf}); the converse is not known, since $(\mathrm H_J)$ is a statement about all nonzero $h\in\Z^3$ whereas close triples constrain only integer points near one ray. Finiteness would give $\mathrm{DD}(\{2,3,5\})$ by Corollary~\ref{cor:conditional}. (2)~Unconditional $\mathrm{DD}(\{2,3,5\})$, e.g.\ with the annulling windows of Theorem~\ref{thm:annul} inside the averaged transfer lemma, which has not been rechecked for windows modified at a single period. The analysis in \cite{TPC} (not audited) indicates that, with this method, density for $2,3,5$ would follow from the finiteness, for every $B$, of the close triples having a near-resonant vector with all coordinates at most $B$, together with two bookkeeping conditions (on the kernels and on the window constant) that have not been carried out; the finiteness condition is weaker than finiteness of all close triples and is open. (3)~A uniform height bound for shifted targets (the least $k$ with $D(k)<r$ as a function of $r$). (4)~Quantitative bounds for the least positive integer indivisible by the third prime in a two-prime ball.

\emph{Coming soon.} A forthcoming article proves diagonal density for any three pairwise coprime bases, and so settles item~(2), by a different argument that uses theorems of Matveev and of Gelfond and Schneider. It does not decide the finiteness of close triples in item~(1). No statement of the present article depends on it.

\section*{Acknowledgement}
The author acknowledges assistance from OpenAI's ChatGPT and Codex and Anthropic's Claude in mathematical discussion, review, calculations, and exposition. The author thanks the developers and the community of Lean and Mathlib. Responsibility for the statements and remaining errors rests with the author.


\begin{thebibliography}{99}
\bibitem{PSM} I. Yaroshevskaya, \emph{Quantitative Bounds for Prime-Square Metrics}, ResearchGate, \href{https://www.researchgate.net/publication/417949239_Quantitative_Bounds_for_Prime-Square_Metrics}{publication 417949239}.
\bibitem{TP} I. Yaroshevskaya, \emph{Three-Prime Square Chains: Exploratory Criteria, Computations, and Research Notes}, ResearchGate, \href{https://www.researchgate.net/publication/417948680_Three-Prime_Square_Chains_Exploratory_Criteria_Computations_and_Research_Notes}{publication 417948680}.
\bibitem{Cert} I. Yaroshevskaya, \emph{An Exact Certificate for Shifted Approximation in Three Prime-Square Chains}, ResearchGate, \href{https://www.researchgate.net/publication/417932583_An_Exact_Certificate_for_Shifted_Approximation_in_Three_Prime-Square_Chains}{publication 417932583}.
\bibitem{TPP} I. Yaroshevskaya, \emph{Certified Bounds and Annulling Windows for the Fourier Loss at the Close Triples of the Square-Power Chains at $2,3,5$}, ResearchGate, \href{https://www.researchgate.net/publication/418015425_Certified_Bounds_and_Annulling_Windows_for_the_Fourier_Loss}{publication 418015425}.
\bibitem{TPC} I. Yaroshevskaya, \emph{Close Triples in the Square-Power Chains: Transference, an Exhaustive Range, and Density Argument}, ResearchGate, \href{https://www.researchgate.net/publication/418057994_Close_Triples_in_the_Square-Power_Chains_Transference_an_Exhaustive_Range_and_Density_Argument}{publication 418057994} (continuation of \cite{TPP}).
\bibitem{MP} I. Yaroshevskaya, \emph{Joint Approximation and the Mixed-Prime Character Group}, \href{https://arxiv.org/abs/2611.08964}{arXiv:2611.08964}.
\bibitem{ABM} L. Au{\ss}enhofer and D. de la Barrera Mayoral, \emph{Linear topologies on $\Z$ are not Mackey topologies}, J. Pure Appl. Algebra \textbf{216} (2012), 1340--1347, \href{https://arxiv.org/abs/1107.2661}{arXiv:1107.2661}.
\bibitem{Matveev} E. M. Matveev, \emph{An explicit lower bound for a homogeneous rational linear form in logarithms of algebraic numbers. II}, Izv. Math. \textbf{64} (2000), no.~6, 1217--1269.
\bibitem{Cassels} J. W. S. Cassels, \emph{An Introduction to the Geometry of Numbers}, Springer, 1959.
\bibitem{Schmidt} W. M. Schmidt, \emph{Diophantine Approximation}, Lecture Notes in Mathematics \textbf{785}, Springer, 1980.
\bibitem{Lean4} L. de Moura and S. Ullrich, \emph{The Lean 4 theorem prover and programming language}, in: Automated Deduction -- CADE 28, Lecture Notes in Computer Science \textbf{12699}, Springer, 2021, 625--635.
\bibitem{Mathlib} The mathlib Community, \emph{The Lean mathematical library}, in: Proceedings of the 9th ACM SIGPLAN International Conference on Certified Programs and Proofs (CPP 2020), ACM, 2020, 367--381.
\end{thebibliography}
\end{document}